\documentclass[11pt]{article}
\usepackage[a4paper,margin=0.86in]{geometry}
\usepackage[T1]{fontenc}
\usepackage[dvipsnames]{xcolor}
\usepackage{lmodern}
\usepackage{amsmath,amssymb,amsthm,mathrsfs}
\usepackage{microtype}
\usepackage{enumitem}
\usepackage[hidelinks]{hyperref}
\setlist[enumerate]{leftmargin=2em,itemsep=2pt,topsep=3pt}
\newtheorem{theorem}{Theorem}[section]
\newtheorem{lemma}[theorem]{Lemma}
\newtheorem{proposition}[theorem]{Proposition}
\newcommand{\NN}{\mathcal{N}}

\newcommand{\B}{\mathcal B(X)}

\newcommand{\Nil}{\mathcal N(X)}

\newcommand{\None}{\mathcal N_1}

\newcommand{\rank}{\operatorname{rank}}
\newcommand{\tr}{\operatorname{tr}}
\newcommand{\C}{\mathbb C}

\title{Surjective Maps Preserving Jordan-Triple Products of Square-Zero }
\author{Khalid Amnchar, Zakariae Aznay, Adel Babbah and  Fadil Chabbabi\\[1mm]
\small Laboratory (A.F.N.L.A), Department of Mathematics, Faculty of Sciences,\\
\small Abdelmalek Essa\^adi University, Tetouan, Morocco\\[1mm]
\small \texttt{f.chabbabi@uae.ac.ma}}
\date{}
\begin{document}
\maketitle
\begin{abstract}
Let $X$ be a complex Banach space of dimension greater than two. In this paper, we give a complete description of the
surjective maps $\Phi:\B\to\B$ satisfying
\[
 (ABA)^2=0\quad\Longleftrightarrow\quad
 (\Phi(A)\Phi(B)\Phi(A))^2=0
 \qquad(A,B\in\B.
\]
No additivity, injectivity, or continuity is assumed. In infinite dimension setting, we will show any such map takes one of the following forms:
$$\Phi(A)=c(A)SAS^{-1} \quad\text{ or} \quad \Phi(A)=c(A)SA^*S^{-1}, \quad A\in \B,$$
where $c: \B\mapsto \C^*$ is a non-zero scalar-valued function. In the first expression  $S:X\to X$ is a bounded invertible 
linear or conjugate-linear operator, whereas in the latter case, $X$ must be reflexive  and $S:X^*\to X$ is a bounded invertible linear or conjugate-linear operator.
In the finite-dimensional setting, the maps  $\Phi$ exhibits the same structural forms modulo a field automorphism of $\mathbb{C}$.
\end{abstract}

\noindent\textbf{Keywords.} Preserver map; Jordan triple product; square-zero operator; non-linear maps.\\
\par\noindent\textbf{2020 Math Subject Classification.}
Primary 47B49; Secondary 47A10, 47L05.

\section{Introduction}

Throughout this paper, $X$ denotes a complex Banach space with
$\dim X>2$. We write $\mathcal{B}(X)$ for the algebra of all
bounded linear operators on $X$, and $X^*$ for its continuous
dual space. In the finite-dimensional case, when $\dim X=n$,
we identify $X$ with $\mathbb{C}^n$ and $\mathcal{B}(X)$
with the matrix algebra $M_n(\mathbb{C})$.
For $T\in\mathcal{B}(X)$, we use the standard notation
$\ker T$, $\operatorname{Ran}T$, $\sigma(T)$, and $r(T)$
for its kernel, range, spectrum, and spectral radius,
respectively.

An operator $T\in\mathcal{B}(X)$ is called
\emph{square-zero} if $T^2=0$, and
\emph{quasi-nilpotent} if $\sigma(T)=\{0\}$, or equivalently,
if $r(T)=0$. We denote by $\Nil$ and $\mathcal{Q}(X)$
the sets of all nilpotent and quasi-nilpotent operators
on $X$, respectively.

For $x\in X$ and $f\in X^*$, we denote by $x\otimes f$
the rank-one operator defined by
\[
(x\otimes f)(y)=f(y)x,\qquad y\in X.
\]
Every rank-one operator on $X$ can be represented in this
form, and every finite-rank operator is a finite sum of
rank-one operators. We denote by $\mathcal{F}(X)$ the space
of all finite-rank operators on $X$, by $\mathcal{F}_1(X)$
the set of all rank-one operators in $\mathcal{B}(X)$,
and by $\None(X)$ the set of all rank-one nilpotent
operators in $\mathcal{B}(X)$. In particular,
\[
\None(X)=
\left\{
x\otimes f:
x\in X\setminus\{0\},\
f\in X^*\setminus\{0\},\
f(x)=0
\right\}.
\]

Recall that the trace of a finite-rank operator
$T\in\mathcal{F}(X)$, denoted by $\operatorname{tr}(T)$,
is well-defined and can be computed as the sum of its
eigenvalues, counted with their algebraic multiplicities.
Moreover, if
\[
T=\sum_{i=1}^{d}a_i(x_i\otimes f_i),
\]
where $a_i\in\mathbb{C}$, $x_i\in X$, and $f_i\in X^*$,
then
\[
\operatorname{tr}(T)=\sum_{i=1}^{d}a_i f_i(x_i).
\]
In particular, for every rank-one operator $T=x\otimes f$,
we have $\operatorname{tr}(T)=f(x)$, moreover, 
\begin{equation}\label{eq:rankone}
T^2=\operatorname{tr}(T)T,
\qquad
r(T)=|\operatorname{tr}(T)|.
\end{equation}
Consequently, a rank-one operator is quasi-nilpotent if
and only if it is nilpotent, which is equivalent to
having zero trace.

In a recent joint work \cite{ChabbabiEtAl2026}, we characterized surjective maps \(\Phi:\mathcal{B}(X)\to\mathcal{B}(X)\) preserving, in both directions, the square-zero condition
\[
(AB)^2=0
\quad\Longleftrightarrow\quad
(\Phi(A)\Phi(B))^2=0,
\qquad A,B\in\mathcal{B}(X).
\]
This result naturally leads us to consider a related preserver problem involving the Jordan triple product. More precisely, motivated by the classical results on Jordan triple maps and their extensions to operator algebras \cite{ChabbabiEtAl2026, AznaChabbabi2026, AznayChabbabi2026, Kuzma2006,  LesnjakSze2006, Lu2003, Molnar2000}, we investigate surjective maps on \(\mathcal{B}(X)\) that preserve the square-zero property of the Jordan triple product \(ABA\).

The main objective of this paper is to characterize all surjective maps
\(\Phi:\mathcal{B}(X)\to\mathcal{B}(X)\) satisfying
\begin{equation}\label{eq:P}
(ABA)^2=0
\quad\Longleftrightarrow\quad
\bigl(\Phi(A)\Phi(B)\Phi(A)\bigr)^2=0,
\qquad A,B\in\mathcal{B}(X).
\end{equation}
We show that every such map is necessarily a nonzero scalar-valued perturbation of an algebra isomorphism or anti-isomorphism. In particular, no additivity, linearity, or continuity assumption is imposed on \(\Phi\).

Our main results are presented in the following two theorems.

\begin{theorem}\label{thm:infinite}
Let $X$ be an infinite-dimensional complex Banach space. A surjective map
$\Phi:\B\to\B$ satisfies \eqref{eq:P} if and only if $\Phi(0)=0$
and one of the following representations holds for every $A\ne0$:
\begin{enumerate}[label=\textup{(\roman*)}]
\item $\Phi(A)=c(A)SAS^{-1}$, where $S:X\to X$ is a bounded bijective
linear or conjugate-linear operator;
\item $\Phi(A)=c(A)SA^*S^{-1}$, where $X$ is reflexive and
$S:X^*\to X$ is a bounded bijective linear or conjugate-linear operator.
\end{enumerate}
Here $c:\B\setminus\{0\}\to\C^*$ satisfies, for every $A\ne0$,
\begin{equation}\label{eq:scalar-infinite}
 \{c(\lambda A)\eta(\lambda):\lambda\in\C^*\}=\C^*,
\end{equation}
where $\eta(\lambda)=\lambda$ if $S$ is linear and
$\eta(\lambda)=\overline\lambda$ if $S$ is conjugate-linear.
\end{theorem}

\begin{theorem}\label{thm:finite}
Let $n\ge3$. A surjective map $\Phi:M_n(\mathbb C)\to M_n(\mathbb C)$
satisfies \eqref{eq:P} if and only if $\Phi(0)=0$ and there exist
$S\in GL_n(\mathbb C)$, a field automorphism $\sigma$ of $\mathbb C$, and
$c:M_n(\mathbb C)\setminus\{0\}\to\C^*$ such that, $\Phi$ takes one of the following forms for all ,
\[
 \Phi(A)=c(A)SA^\sigma S^{-1}, 
 \qquad\text{or}\qquad
 \Phi(A)=c(A)S(A^\sigma)^tS^{-1}\qquad A\in \B.
\]
Here $A^\sigma$ denotes entrywise application of $\sigma$, and
\begin{equation}\label{eq:scalar-finite}
 \{c(\lambda A)\sigma(\lambda):\lambda\in\C^*\}=\C^*
 \quad(A\ne0).
\end{equation}
\end{theorem}

The paper is organized as follows. Section~\ref{section:r1} presents preliminary results on rank-one operators. We then introduce the sets $\mathcal{Z}(B)$ and $\Gamma(B)$ and establish several properties that will be used throughout the paper.

Section~\ref{section:lemmas} is devoted to auxiliary results concerning surjective maps $\Phi:\mathcal{B}(X)\to\mathcal{B}(X)$ satisfying condition~\eqref{eq:P}. We show that such maps preserve the sets $\mathcal{Z}(B)$ and $\Gamma(B)$, proportionality between operators, in both directions. We also prove that $\Phi$ preserves rank-one nilpotent operators and the relation $\sim$ on this set, also in both directions.

Finally, in Section~\ref{section:proof}, we prove the main theorems. We first consider the case $\dim X\geq 4$ and then give a separate argument for the  case $\dim X=3$.

\section{Auxiliary results on the rank one operator }\label{section:r1}
Recall that two rank-one operators \(M,N\in\mathcal B(X)\) are said to be related, and we write \(M\sim N\), if they have the same range or the same kernel. More precisely,
\[
M\sim N
\quad\Longleftrightarrow\quad
\operatorname{Ran}M=\operatorname{Ran}N
\quad\text{or}\quad
\operatorname{Ker}M=\operatorname{Ker}N.
\]
This relation has been considered by several authors and has been characterized in various settings; see, for instance, \cite{HP, LSS}. In particular, the following proposition, established in \cite{HP}, provides an algebraic characterization of this relation on the set of rank-one nilpotent operators.
\begin{proposition}\cite{HP}\label{prop:linear_indep_equiv} 
Let $M, N \in \mathcal{N}_1(X)$ be linearly independent. Then the following conditions are equivalent:
\begin{enumerate}
    \item[\rm (1)] $M \sim N$;
    \item[\rm (2)] There exists an operator $B \in \mathcal{N}_1(X)$, which is neither a scalar multiple of $M$ nor of $N$, such that for every $T \in \mathcal{B}(X)$,
    \[
    MTM \notin \mathcal{N}_1(X) \quad \text{and} \quad NTN \notin \mathcal{N}_1(X) \implies BTB \notin \mathcal{N}_1(X).
    \]
\end{enumerate}
\end{proposition}

The following lemma (see \cite{LSS}) gives a useful characterization of linear dependence among two operators and the identity, and it will be used extensively throughout this section and what follows.
\begin{lemma}\cite{LSS}\label{lem:linear_span}
Let $T, S \in \mathcal{B}(X)$. Assume that for every $x \in X$, the vector $Tx$ belongs to the linear span of $x$ and $Sx$. Then there exist scalars $\lambda, \mu \in \mathbb{C}$ such that $T = \lambda I + \mu S$.
\end{lemma}

For every $B \in \B$, define
\[
\mathcal{Z}(B) = \{A \in \mathcal{B} : (ABA)^2 = 0\}.
\]
The following lemma establishes several basic properties of the set $\mathcal{Z}(B)$ and characterizes scalar and square-zero operators through these sets.
\begin{lemma}\label{lem:basic-properties-Z}
Let $B\in \B$. Then the following assertions hold:
\begin{enumerate}
     \item[\rm (i)] for a rank-one operator $R = x \otimes f$  with $x \in X$ and $f \in X^*$, and   $B \in \B$, we have:  $$R \in \mathcal{Z}(B) \iff \operatorname{tr}(RBR) = 0 \iff f(Bx) f(x) = 0.$$
    \item[\rm (ii)] $\mathcal{Z}(B) = \B \iff B = 0$, and  $\mathcal{Z}(B) = \{A \in \B : A^4 = 0\} \iff B=\alpha I$ for some  $\alpha\in \C^* $.
    \item[\rm (iii)] $\displaystyle\bigcap_{B \in \B} \mathcal{Z}(B) = \{A \in \mathcal{B} : A^2 = 0\}$.    
\end{enumerate}
\end{lemma}

\begin{proof}
\noindent
\textbf{(i)} The first follows directly from the identity: 
    \[
    (RBR)^2 =\tr(RBR)RBR=f(Bx)^2 f(x) R,  \qquad (B \in \B).
    \]
\noindent
\textbf{(ii)} If $B = 0$, then $(ABA)^2 = 0$ for all $A \in \B$. Conversely, if $B \neq 0$, choose $x \in X$ such that $Bx \neq 0$. By the Hahn-Banach theorem, there exists $f \in X^*$ such that $f(x) \neq 0$ and $f(Bx) \neq 0$. For $R = x \otimes f$, we have  $(RBR)^2=f(Bx)^2 f(x) R \neq 0$, so $R \notin \mathcal{Z}(B)$, which contradicts the assumption proving $\mathcal{Z}(B)= \B$. 

Now, if $B=\alpha I$, for some nonzero scalar $\alpha \in \C$,  the identity  $\mathcal{Z}(B) = \{A \in \mathcal{B} : A^4 = 0\}$ is  immediate. Conversely, suppose that there exists $x \in X$ such that $x$ and $Bx$ are linearly independent. By the Hahn-Banach theorem, there exists $f \in X^*$ such that $f(x) \neq 0$ and $f(Bx) = 0$. Setting $R = x \otimes f$, we find that $(RBR)^2 = 0$, whereas $R^4 = f(x)^3 x \otimes f \neq 0$, which contradicts the initial assumption.

\medskip
\noindent
\textbf{(iii)} If $A^2 = 0$, then $(ABA)^2 = 0$ for all $B \in \B$, and thus $A \in \bigcap \mathcal{Z}(B)$. Conversely, if $A^2 \neq 0$, choose $x \in X$ with $A^2x \neq 0$ and $f \in X^*$ such that $f(Ax) \neq 0$ and $f(A^2x) \neq 0$. For $R = x \otimes f$, we have $(ARA)^2 = f(Ax)f(A^2x) Ax \otimes f \neq 0$, this contradicts  the assumption that $A$ belongs to every $\mathcal{Z}(B)$. Therefore, $A^2 = 0$.
\end{proof}

The following lemma gives a necessary and sufficient condition for two operators to be proportional.
\begin{lemma}\label{lem:proportionality}
Let $X$ be a complex Banach space with $dim (X)\ge 3$, and let $A, B \in \B$. Then $\mathcal{Z}(A) = \mathcal{Z}(B)$ if and only if $A$ and $B$ are proportional.
\end{lemma}

\begin{proof} It suffices to prove the forward implication, since the converse is immediate.  Suppose  that $\mathcal{Z}(B)=\mathcal{Z}(C)$.
Fix $x\in X\setminus\{0\}$ and consider
\[
\mathcal{H}_x
=\{f\in X^*:f(x)=1\}.
\]
For any $f\in\mathcal{H}_x$, the rank-one operator
$P=x\otimes f$ is an idempotent. Moreover,
\[
(PBP)^2=f(Bx)^2P.
\]
Consequently, since $P\in\mathcal{Z}(B)$ if and only if
$P\in\mathcal{Z}(C)$, we obtain
\[
f(Bx)=0
\quad\Longleftrightarrow\quad
f(Cx)=0,
\qquad f\in\mathcal{H}_x.
\]
Set
\[
H_1=\{f\in X^*:f(Bx)=0\},
\qquad
H_2=\{f\in X^*:f(Cx)=0\}.
\]
Thus,
\[
H_1\cap\mathcal{H}_x
=H_2\cap\mathcal{H}_x.
\]
By a standard geometric argument, we obtain $H_1 = H_2$. Consequently, $Bx$ and $Cx$ are linearly dependent for every $x \in X$. It follows that $B$ and $C$ are proportional, which completes the proof.
\end{proof}

For $B \in \B$, define
\[
\Gamma(B) = \{T \in \B : \mathcal{Z}(B) \cap \mathcal{Z}(I) \subseteq \mathcal{Z}(T)\}.
\]
In particular, $T \in \Gamma(B)$ if and only if, for every nilpotent operator $A \in \mathcal{N}(X)$ of order at most $4$,
\[
(ABA)^2 = 0 \implies (ATA)^2 = 0.
\]
The following lemmas describe the $\Gamma$-set of a rank-one operator plus the identity.
\begin{lemma}\label{lem:rankone-line}
If $\dim X\ge3$ and $R$ is a rank one operator, then 
\[
 \Gamma(I+R)=\operatorname{span}\{I,R\}.
\]
\end{lemma}

\begin{proof}
Write $R=x\otimes f$, where $x\in X\setminus\{0\}$
and $f\in X^*\setminus\{0\}$. We first prove that
\[
\operatorname{span}\{I,R\}\subseteq \Gamma(I+R).
\]
Let $D=\alpha I+\beta R$, where $\alpha,\beta\in\mathbb C$,
and suppose that $A\in\mathcal B(X)$ satisfies
\[
A^4=0,\qquad (A(I+R)A)^2=0.
\]
Put $B=ARA$, then $B=Ax\otimes(f\circ A),$ and $B^2=\tr(B) B$. Expanding $(A(I+R)A)^2=0$ gives
\[
A^3RA+ARA^3+B^2=0.
\]
Taking traces and using
\[
\operatorname{tr}(A^3RA)
=\operatorname{tr}(ARA^3)
=\operatorname{tr}(A^4R)=0,
\]
it follows that  $\tr(B^2)=\tr(B)^2=0$, and thus $B^2=0$. Therefore $A^3RA+ARA^3=0$, and 
\[
(ADA)^2
=(\alpha A^2+\beta B)^2
=\alpha^2A^4
+\alpha\beta(A^3RA+ARA^3)
+\beta^2B^2=0.
\]
Hence $\operatorname{span}\{I,R\}\subset \Gamma(I+R)$. 

Conversely, let $D\in \Gamma(I+R)$. We first show that $Du\in \C u$  for every $u\in\ker f$. On the contrary, suppose that there exits $u\in\ker f$ such that 
$Du\notin\mathbb Cu$. Choose
$v\notin\operatorname{span}\{u,Du\}$ and define
a finite-rank operator $A$ by
\[
Au=0,\qquad Av=u,\qquad A(Du)=v,
\]
with $A=0$ on a closed complement of
$\operatorname{span}\{u,v,Du\}$.
Then $A^3=0$ and $
\operatorname{Ran}A^2=\mathbb Cu\subseteq\ker f.$ In particular, $f(A^2x)=0$, and so
\[
(A(I+R)A)^2=(ARA)^2
=f(A^2x)ARA=0.
\]
On the other hand, we have  $(ADA)^2v=v\neq0$, which contradicts the assumption. Hence $Du\in\mathbb Cu$ for every $u\in\ker f$. Therefore, there exists $\alpha \in \C $ and $y\in X$ such that
\[
D=\alpha I+y\otimes f
\]
We claim that $y\in \C x$. Otherwise, choose
$z\notin\operatorname{span}\{x,y\}$ such that
$f(z)\neq0$. Define a finite-rank operator $A$ by
\[
Ax=z,\qquad Ay=x,\qquad Az=0,
\]
with $A=0$ on a closed complement of
$\operatorname{span}\{x,y,z\}$.
Then $A^3=0$ and $A^2x=0$. Consequently,
\[
(A(I+R)A)^2=(ARA)^2
=f(A^2x)ARA=0.
\]
On the other hand, $(ADA)^2x=f(z)^2x\neq0$, which contradicts the fact that $D\in \Gamma(I+R)$.
Hence $y=\beta x$ for some $\beta\in\mathbb C$,
and therefore
\[
D=\alpha I+\beta R.
\]
This proves the reverse inclusion.
\end{proof}
For a general operator when the dimension is at least $4$, we only have the following inclusion for $\Gamma$-sets.
\begin{lemma}\label{lem:universal-upper}
Suppose that  $\dim X\ge4$, then for every $B\in \B$, we have 
\[
 \Gamma(B)\subseteq\operatorname{span}\{I,B\}
\]
\end{lemma}

\begin{proof}
Let $D\in \Gamma(B)$. We claim that
\[
Dx\in\operatorname{span}\{x,Bx\}, \quad \text{for every }
\qquad x\in X.
\]
Suppose, on the contrary, that there exists a nonzero vector
$x\in X$ such that $ Dx\notin\operatorname{span}\{x,Bx\}.$
Since $\dim X\geq 4$, we can choose $v\notin\operatorname{span}\{x,Bx,Dx\}$ and define a finite-rank operator $A\in\mathcal{B}(X)$ by
\[
Ax=ABx=0,\qquad A(Dx)=v,\qquad Av=x,
\]
and let $A$ vanish on a closed complement of
$\operatorname{span}\{x,Bx,Dx,v\}$.
Then $A^3=0$ and $\operatorname{Ran}(A^2)=\mathbb{C}x$.
In particular, we have  $(ABA)^2=0$. On the other hand, $(ADA)^2v=v\neq0,$  which contradicts  the assumption that $D\in \Gamma(B)$. Therefore, $ 
Dx\in\operatorname{span}\{x,Bx\}$ for every $ x\in X.$ 
Now, by   Lemma~\ref{lem:linear_span} yields $D\in\operatorname{span}\{I,B\}$, and this completes the proof.
\end{proof}

The following lemma characterizes rank-one nilpotent operators via $\Gamma$-sets.
\begin{lemma}\label{lem:nilpotent-detection}
Suppose that $\dim X\geq 4$ and let $0\neq N\in\mathcal B(X)$
satisfy $N^2=0$. Then
\[
\operatorname{rank}N=1
\quad\Longleftrightarrow\quad
N\in\Gamma(I+N).
\]
\end{lemma}

\begin{proof}
If $\operatorname{rank}N=1$, Lemma~\ref{lem:rankone-line} gives
$
\Gamma(I+N)=\operatorname{span}\{I,N\},
$
and thus $N\in \Gamma(I+N)$. Conversely, suppose that $\operatorname{rank}N\geq 2$.
Choose linearly independent vectors
$x_1,x_2\in\operatorname{Ran}N$ and
$y_1,y_2\in X$ such that
\[
Ny_1=x_1,\qquad Ny_2=x_2.
\]
Since $N^2=0$, the vectors
$x_1,y_1,x_2,y_2$ are linearly independent. Define $A\in\mathcal B(X)$ by
\[
Ax_1=y_1, \quad Ay_1=0,\quad  Ax_2=2x_1+y_2, \quad  Ay_2=-x_1,
\]
and let $A=0$ on a closed complement of
$\operatorname{span}\{x_1,y_1,x_2,y_2\}$. In particular, we have  $A^4=0$. Set
\[
S=A(I+N)A,\qquad K=ANA.
\]
Then
$$Sx_1=y_1,\quad Sy_1=0, \quad Sx_2=x_1+y_2+2y_1, \quad Sy_2=-y_1,$$
and 
$$Ky_1=Ky_2=0,\quad Kx_1=y_1, \quad Kx_2=2x_1+y_2.$$
Consequently,
\[
S^2=0,\qquad K^2x_2=2y_1\neq0.
\]
Thus
\[
A^4=0,\qquad
(A(I+N)A)^2=0,\qquad \text{ but }\quad 
(ANA)^2\neq0.
\]
Hence $N\notin \Gamma(I+N)$, which completes
the proof.
\end{proof}

\section{Preliminary Lemmas}\label{section:lemmas}
In this section, we establish several preliminary lemmas for surjective maps $\Phi:\B\to\B$ satisfying \eqref{eq:P} in order to prove our main results. 

We begin with the following lemma, which follows directly from \eqref{eq:P} and the surjectivity of $\Phi$.

\begin{lemma}\label{lem:invariants}
Let $\dim X\geq 2$, and let
$\Phi:\mathcal{B}(X)\to\mathcal{B}(X)$ be a surjective map
satisfying \eqref{eq:P}. Then, for every
$B\in\mathcal{B}(X)$,
\[
\Phi(\mathcal{Z}(B))=\mathcal{Z}(\Phi(B))
\quad\text{and}\quad
\Phi(\Gamma(B))=\Gamma(\Phi(B)).
\]
Consequently, the following properties hold:
\begin{enumerate}[label=\textup{(\roman*)}]
    \item $\Phi(0)=0$, and $\Phi(A)\neq 0$ for every
    nonzero $A\in\mathcal{B}(X)$;
    \item $A^4=0$ if and only if $\Phi(A)^4=0$;
    \item $A^2=0$ if and only if $\Phi(A)^2=0$;
    \item $\Phi(\mathbb{C}^*I)=\mathbb{C}^*I$.
\end{enumerate}
In particular, $\Phi$ preserves proportionality in both
directions; that is, $A$ and $B$ are proportional if and
only if $\Phi(A)$ and $\Phi(B)$ are proportional.
\end{lemma}

\begin{proof}
The first two identities follow directly from the
surjectivity of $\Phi$ and the preservation property
\eqref{eq:P}. The remaining assertions are immediate
consequences of these identities and the characterizations
established in Lemmas~\ref{lem:basic-properties-Z} and~\ref{lem:proportionality}.
\end{proof}

Multiplying $\Phi$ by a nonzero scalar preserves both its
surjectivity and property~\eqref{eq:P}. Since
$\Phi(I)=\alpha I$ for some $\alpha\in\mathbb{C}^*$,
we may therefore assume, without loss of generality, that
\[
\Phi(I)=I.
\]

\begin{lemma}\label{prop:N1-preservation}
If $\dim X\geq 4$, then every surjective map $\Phi$
satisfying \eqref{eq:P} preserves $\NN_1(X)$ in both
directions.
\end{lemma}

\begin{proof}
Let $N\in\NN_1(X)$, and set
$M=\Phi(N)$ and $B=\Phi(I+N)$.
By Lemmas~\ref{lem:rankone-line},
\ref{lem:universal-upper}, and~\ref{lem:invariants},
we have
\[
\Phi(\operatorname{span}\{I,N\})
=\Phi(\Gamma(I+N))
=\Gamma(B)
\subseteq\operatorname{span}\{I,B\}.
\]
Since $I$ and $M$, as well as $I$ and $B$, are linearly
independent (by Lemma~\ref{lem:invariants}), it follows
that
\[
B=\alpha I+\beta M
\]
for some $\alpha,\beta\in\mathbb{C}^*$.
Moreover, since $M\in\Gamma(B)$, Lemma~\ref{lem:nilpotent-detection},
applied to $(\beta/\alpha)M$, yields $\rank M=1$.
On the other hand, since $N^2=0$, Lemma~\ref{lem:invariants}
implies that $M^2=0$. Hence $M\in\NN_1(X)$.

Conversely, let $M\in\NN_1(X)$, and choose
$N\in\mathcal{B}(X)$ such that $\Phi(N)=M$.
By surjectivity, there exists $B\in\mathcal{B}(X)$
such that $\Phi(B)=I+M$. Since $M\in\Gamma(I+M)$,
the equality in Lemma~\ref{lem:invariants} gives
\(
M\in\Phi(\Gamma(B)).
\)
Thus, there exists $A\in\Gamma(B)$ such that
$\Phi(A)=M=\Phi(N)$. Using the preservation property
\eqref{eq:P} and the preceding lemmas, we obtain
\[
N\in\Gamma(B)\subseteq\operatorname{span}\{I,B\}.
\]
Since $I$ and $N$ are linearly independent, we may write
\[
B=\alpha I+\beta N
\]
for some $\alpha,\beta\in\mathbb{C}^*$.
Finally, as $N^2=0$ and $N\in\Gamma(B)$, another
application of Lemma~\ref{lem:nilpotent-detection}
to $(\beta/\alpha)N$ yields $\rank N=1$.
Therefore $N\in\NN_1(X)$, and this completes the proof.
\end{proof}

\begin{lemma}\label{lem:rankone-other}
Let $\dim X\geq4$. If $\Phi$ is a surjective maps satisfies \eqref{eq:P} and  there exists a scalar-valued function
$\lambda:\mathcal N_1(X)\to\mathbb C^*$ such that
\[
\Phi(N)=\lambda(N)N,
\qquad \text{ for every } \quad \,N\in\mathcal N_1(X).
\] Then $\Phi(R)\in\mathbb C^*R$
for every nonzero rank-one operator $R$.
\end{lemma}

\begin{proof}
In view of our normalization, it suffices to consider a
non-nilpotent rank-one operator $R=x\otimes f$, where
$f(x)\neq0$. Put $D=\Phi(R)$. Since $\Phi$ preserves
square-zero operators in both directions, we have $D^2\neq0$.

\medskip
\noindent\textbf{Step 1 :} We claim that 
\[
\operatorname{span}\{y\in X:f(y)\neq0,\ y\notin\mathbb Cx\}=X.
\]
Indeed, choose $v\notin\mathbb Cx$ and let $z\in X$ be arbitrary.
For $t\in\mathbb C$, put $y_t=z+tv$. The condition
$y_t\in\mathbb Cx$ can hold for at most one value of $t$,
and so can the condition $f(y_t)=0$. Hence, we may choose
distinct $t_1,t_2\in\mathbb C$ such that
\[
f(y_{t_i})\neq0,\qquad y_{t_i}\notin\mathbb Cx,
\quad i=1,2.
\]
Since $z=\frac{t_2y_{t_1}-t_1y_{t_2}}{t_2-t_1},$ then  the asserted  property follows.

\medskip
\noindent\textbf{Step 2. $\operatorname{rank}D=1$.}
Let $y\in X$ satisfy $f(y)\neq0$ and $y\notin\mathbb Cx$.
Choose $g\in X^*$ such that $g(y)=0$, $g(x)\neq0$
and set $N=y\otimes g$. Then
\[
N^2=0,\qquad RNR=f(y)g(x)R.
\]
In particular, taking $\displaystyle t=-\frac{f(x)}{2f(y)g(x)},$ we obtain
\[
\big((I+tN)R(I+tN)\big)^2=0.
\]
On the other hand, since $N\in\mathcal N_1(X)$,
Lemmas~\ref{lem:rankone-line} and~\ref{lem:universal-upper}
give
\begin{equation}\label{eq:line-preserved}
\Phi(\operatorname{span}\{I,N\})
=\operatorname{span}\{I,N\}.
\end{equation}
Consequently, there exist $a,b\in\mathbb C^*$ such that
\[
\Phi(I+tN)=aI+bN.
\]
Applying the preservation condition to the preceding
square-zero relation and using $N^2=0$, we get
\[
\big((aI+bN)D(aI+bN)\big)^2
=a^4D^2+2a^3bDND=0.
\]
Thus,
\begin{equation}\label{eq:DND}
DND=-\frac{a}{2b}D^2.
\end{equation}
It follows that $\operatorname{Ran}D^2=\mathbb C Dy$. In particular, $\operatorname{rank}D^2=1$ and
$Dy\in\operatorname{Ran}D^2$ for every $y$ such that $f(y)\ne 0$ and $y\notin \C x$. By Step~1  we conclude that
\[
\operatorname{Ran}D\subseteq\operatorname{Ran}D^2, \qquad \text{ and hence} \qquad \operatorname{rank}D=1.
\]

\medskip
\noindent\textbf{Step 3. } The rank-one operators $D$ and $R$ are proportional.  
Write $D=u\otimes h$, where $h(u)\neq0$.
Let $y\in X$ and $g\in X^*$ satisfy $g(y)=0$, and put
$N=y\otimes g$. We have
\[
RNR=f(y)g(x)R,\qquad
DND=h(y)g(u)D.
\]
Since $R^2\neq0$ and $D^2\neq0$, the existence of a scalar
$t\in\mathbb C$ such that
\[
\big((I+tN)R(I+tN)\big)^2=0
\]
is equivalent to $f(y)g(x)\neq0$. Using
\eqref{eq:line-preserved} and the preservation condition
once again, we obtain
\[
f(y)g(x)\neq0
\iff h(y)g(u)\neq0.
\]
Equivalently,
\[
g(Ry)=0\iff g(Dy)=0,
\qquad\text{whenever }g(y)=0.
\]
It follows from \cite[Lemma~2.4]{LSS} that
\[
D=\alpha I+\beta R
\]
for some $\alpha,\beta\in\mathbb C$. Since both $D$ and
$R$ have rank one and $\dim X\geq4$, we necessarily have
$\alpha=0$ and $\beta\neq0$. Consequently,
\[
\Phi(R)=\beta R\in\mathbb C^*R.
\]
 This completes the proof.
\end{proof}

\begin{lemma}\label{lem:relation}
    Suppose $\dim X\ge4$ and $\Phi$ is surjective, satisfies \eqref{eq:P}. Then $\Phi$ preserves linear dependence in both directions between rank-one nilpotents operators, and for all $T, S \in \mathcal{N}_1(X)$, the following relations holds
\[
T \sim S \iff \Phi(T) \sim \Phi(S).
\]
\end{lemma}
\begin{proof}
    The first assertion is the consequence of Lemma~\ref{lem:invariants}, and the second assertion is the consequence of Proposition~\ref{prop:linear_indep_equiv} and Lemma~\ref{prop:N1-preservation}.
\end{proof}
\section{Proof of Main Theorems}\label{section:proof}

We are now ready to prove the main results of the paper. The proof is divided into two parts according to the dimension of $X$. We first consider the case $\dim X\geq 4$, where the results established in the preceding sections allow us to characterize the map $\Phi$. We then turn to the remaining case $\dim X=3$, by using  the specific algebraic properties of $M_3(\mathbb{C})$.

\subsection{Proof of Theorems~\ref{thm:infinite} and \ref{thm:finite} when $\dim X\ge 4$}
We begin with the case $\dim X\geq 4$. Only the direct implication of each theorem requires proof, as the converse is immediate. Assume that $\Phi:\B\to\B$ is a surjective map satisfying \eqref{eq:P}. By Lemma~\ref{lem:relation}, $\Phi$ satisfies all the hypotheses of \cite[Proposition~2.13]{HP}. Hence there exists a non-vanishing scalar function $\lambda:\mathcal{N}_1(X)\to\mathbb{C}^*$ such that one of the following holds:
\begin{enumerate}
    \item[\rm (i)] If $\dim X=\infty$, then either:
    \begin{itemize}
        \item there exists an invertible bounded linear or conjugate-linear operator $A:X\to X$ such that $\Phi(T)=\lambda(T)ATA^{-1}$ for all $T\in\mathcal{N}_1(X)$;
        \item or $X$ is reflexive and there exists an invertible bounded linear or conjugate-linear operator $A:X^*\to X$ such that $\Phi(T)=\lambda(T)AT^*A^{-1}$ for all $T\in\mathcal{N}_1(X)$.
    \end{itemize}
    \item[\rm (ii)] If $\dim X=n\ge 4$, then there exist an invertible matrix $A$ and a field automorphism $\tau$ of $\mathbb{C}$ such that, for all $T\in\mathcal{N}_1(X)$,
    \[
    \Phi(T)=\lambda(T)AT^\tau A^{-1} \qquad \text{or} \qquad \Phi(T)=\lambda(T)A(T^\tau)^t A^{-1},
    \]
    where $T^\tau$ is obtained by applying $\tau$ entry-wise.
\end{enumerate}

Replacing $\Phi$ by $T\mapsto A^{-1}\Phi(T)^{\diamond}A$ with $X^{\diamond}\in\{X,X^*, X^{\tau^{-1}}, (X^*)^{\tau^{-1}}\}$, the resulting maps  preserves all hypotheses on $\Phi$. Thus, without loss of generality, we may assume $\Phi(I)=I$ and 
$$\Phi(N)=\lambda(N)N,\quad \text{ for every } \quad N\in\mathcal{N}_1(X).$$
By Lemma~\ref{lem:rankone-other}, this formula extends to all nonzero rank-one operators.

It remains to show that $\Phi(B)\in\mathbb{C}B$ for every $B\in\B$. Fix $B\in\B$ and set $D=\Phi(B)$. For any $x\in X\setminus\{0\}$ and $f\in X^*\setminus\{0\}$ with $f(x)\neq 0$, put $R=x\otimes f$. Since $\Phi(R)\in\mathbb{C}^*R$ and $\Phi$ preserves square-zero operators in both directions via \eqref{eq:P}, we have
\[
(RBR)^2=0 \iff (\Phi(R)\Phi(B)\Phi(R))^2=0 \iff (RDR)^2=0,
\]
and therefore $f(Bx)=0 \iff f(Dx)=0$. Arguing as in the proof of Lemma~\ref{lem:proportionality}, we conclude that $D$ is a scalar multiple of $B$. This completes the proof for $\dim X\ge 4$.

\subsection{The proof of Theorem \ref{thm:finite} when $dim X=3$}
We now turn to the proof of Theorem~\ref{thm:finite} in the case  $dim X=3$. Let
$\Phi:M_3(\mathbb C)\to M_3(\mathbb C)$ be a surjective map
satisfying the relation $\eqref{eq:P}$
As established in the preceding results, we may assume that
$\Phi(I)=I$, in particular,
\[
A^2=0\iff \Phi(A)^2=0.
\]
We shall use the notation
\[
\mathcal J_3=
\{N\in M_3(\mathbb C):N^3=0,\ N^2\neq0\},
\]

\begin{lemma}\label{lem:GL3}
For every $A\in M_3(\mathbb C)$, the following are equivalent:
\[
A\text{ is singular}
\iff
\exists N\in\mathcal J_3
\text{ such that }(ANA)^2=0.
\]
\end{lemma}

\begin{proof}
Suppose first that $A$ is invertible. For any
$N\in\mathcal J_3$, the equality $(ANA)^2=0$ is equivalent to
\[
NA^2N=0.
\]
Sylvester's rank inequality therefore gives $\operatorname{rank}(NA^2N)
\geq 2+2-3=1,$ which is a contradiction.

Conversely, suppose that $A$ is singular and put $T=A^2$. 
We can chose a plane $H$ and a line $L\subset H$ such that $T(H)\subseteq L$.  choose $N\in\mathcal J_3$ such that
\[
\operatorname{Ran}N=H,\qquad \ker N=L.
\]
 In particular, 
\[
NTN=0, \quad \text{ and} \quad (ANA)^2=A(NA^2N)A=0.
\]
\end{proof}
We now use this characterization on invertible matrices  to establish the following Lemma.

\begin{lemma}\label{lem:invertibility-M3}
The map $\Phi$ preserves invertibility in both directions;
that is,
\[
A\in GL_3(\mathbb C)
\iff
\Phi(A)\in GL_3(\mathbb C).
\]
\end{lemma}

\begin{proof}
We first observe that $\Phi$ preserves $\mathcal J_3$
in both directions. Indeed, in dimension three,
\[
N\in\mathcal J_3
\iff N^4=0\text{ and }N^2\neq0.
\]
The conditions $N^4=0$ and $N^2\neq0$ are  preserved by $\Phi$. Surjectivity then yields
\[
\Phi(\mathcal J_3)=\mathcal J_3.
\]
Now, suppose that $A$ is singular. By
Lemma~\ref{lem:GL3}, there exists $N\in\mathcal J_3$ such that
\[
(ANA)^2=0.
\]
Applying \eqref{eq:P}, we obtain
\[
\big(\Phi(A)\Phi(N)\Phi(A)\big)^2=0.
\]
Since $\Phi(N)\in\mathcal J_3$, another application of
Lemma~\ref{lem:GL3} shows that $\Phi(A)$ is singular.

The converse follows in the same way, using the surjectivity
of $\Phi$ and its preservation of $\mathcal J_3$.
Thus $\Phi$ preserves invertibility in both directions.
\end{proof}

\medskip

\noindent
The next Lemma characterizes  the rank-one
matrices via the invertible matrices and the square zero property.

\begin{lemma}\label{lem:rankone-M3}
For every nonzero $B\in M_3(\mathbb C)$,
\[
\operatorname{rank}B=1
\iff
\exists A\in GL_3(\mathbb C)
\text{ such that }(ABA)^2=0.
\]
Consequently, $\Phi$ preserves the rank-one matrices
in both directions.
\end{lemma}

\begin{proof}
Suppose first that $\operatorname{rank}B=1$.
We can choose an invertible matrix $T$ such that
\[
T(\operatorname{Ran}B)\subseteq\ker B.
\]
Since every invertible complex matrix admits an invertible
square root, there exists $A\in GL_3(\mathbb C)$ such that
$A^2=T$. Hence
\[
BA^2B=0,\qquad \text{ and }\quad (ABA)^2=A(BA^2B)A=0.
\]
Conversely, suppose that $A$ is invertible and
$(ABA)^2=0$. Then $BA^2B=0$. By Sylvester's rank inequality,
\[
0=\operatorname{rank}(BA^2B)
\geq 2\operatorname{rank}B-3.
\]
Thus $\operatorname{rank}B\leq1$, and since $B\neq0$,
we obtain $\operatorname{rank}B=1$.

The preservation of invertibility, together with
\eqref{eq:P} shows
that $\Phi$ preserves the nonzero rank-one matrices in both directions.
\end{proof}

\begin{proof}[Proof of Theorem~\ref{thm:finite} when $dim ~X=3$]
  Since $\Phi$ preserves both the set of rank-one matrices and the set of square-zero matrices, it follows that $\Phi$ preserves $\mathcal{N}_1(\mathbb{C}^3)$ in both directions. Moreover, $\Phi$ preserves the relation $\sim$ (see Proposition~\ref{prop:linear_indep_equiv}) as well as proportionality among rank-one matrices. By \cite[Proposition~2.13]{HP}, the restriction of $\Phi$ to $\mathcal{N}_1(\mathbb{C}^3)$ must be of one of the standard forms. Arguing as in the preceding cases, we obtain the same representation for $\Phi$ on the whole space $M_3(\mathbb{C})$.
\end{proof}


\begin{thebibliography}{99}

\bibitem{ChabbabiEtAl2026}
K.~Amnchar, Z.~Aznay, A.~Babbah and F.~Chabbabi,
Surjective maps preserving products with square zero,
\emph{arXiv preprint} arXiv:2611.39938 (2026).
\bibitem{AznaChabbabi2026}
Z.~Aznay and F.~Chabbabi,
Surjective maps preserving quasi-nilpotence of products of operators,
\emph{arXiv preprint} arXiv:2610.21840 (2026).

\bibitem{AznayChabbabi2026}
Z.~Aznay and F.~Chabbabi,
Spectral isometries and invertibility preservers on Banach algebras,
\emph{arXiv preprint} arXiv:2611.26462 (2026).
\bibitem{DHB}
S.~Du, J.~Hou and Z.~Bai,
Nonlinear maps preserving similarity on $\mathcal{B}(H)$,
\emph{Linear Algebra Appl.} \textbf{422} (2007), no.~2--3, 506--516.

\bibitem{DKLLP}
M.~Dobovi\v sek, B.~Kuzma, G.~Le\v snjak, C.-K.~Li and T.~Petek,
Mappings that preserve pairs of operators with zero triple Jordan product,
\emph{Linear Algebra Appl.} \textbf{426} (2007), 255--279.

\bibitem{HP}
R.~Hosseinzadeh and T.~Petek,
Maps preserving ascent or descent of triple Jordan product,
\emph{Adv. Oper. Theory} \textbf{9} (2024), Article~60.

\bibitem{Kuzma2006}
B.~Kuzma,
Jordan triple product homomorphisms,
\emph{Monatsh. Math.} \textbf{149} (2006), 119--128.

\bibitem{LesnjakSze2006}
G.~Le\v{s}njak and N.-S.~Sze,
On injective Jordan semi-triple maps on matrix algebras,
\emph{Linear Algebra Appl.} \textbf{414} (2006), 383--388.

\bibitem{LSS}
C.-K.~Li, P.~\v Semrl and N.-S.~Sze,
Maps preserving the nilpotency of products of operators,
\emph{Linear Algebra Appl.} \textbf{424} (2007), 222--239.

\bibitem{Lu2003}
F.~Lu,
Jordan triple maps,
\emph{Linear Algebra Appl.} \textbf{375} (2003), 311--317.

\bibitem{Molnar2000}
L.~Moln\'ar,
On isomorphisms of standard operator algebras,
\emph{Studia Math.} \textbf{142} (2000), no.~3, 295--302.

\bibitem{Semrl2006}
P.~\v{S}emrl,
Maps on matrix spaces,
\emph{Linear Algebra Appl.} \textbf{413} (2006), 364--393.

\bibitem{WangFangJi2008}
M.~Wang, L.~Fang and G.~Ji,
Linear maps preserving idempotency of products or triple Jordan products of operators,
\emph{Linear Algebra Appl.} \textbf{429} (2008), no.~1, 181--189.

\end{thebibliography}
\end{document}